\documentclass[11pt,reqno]{amsart}
\usepackage[margin=1in]{geometry}
\usepackage{amssymb}
\usepackage{array}
\newcolumntype{C}{w{c}{1.5em}}
\newcommand{\mminus}{\llap{$-$}}
\usepackage{latexml}
\usepackage{lmodern,microtype}
\usepackage[hidelinks]{hyperref}

\newtheorem{lemma}{Lemma}[section]
\newtheorem{theorem}[lemma]{Theorem}

\numberwithin{equation}{section}

\DeclareMathOperator{\rank}{rank}
\newcommand{\Q}{\mathbb Q}
\newcommand{\R}{\mathcal R}

\def\van{van}
\iflatexml\else
\def\van{\textsc{\NoCaseChange{van}}}
\fi
\title{A deterministic polynomial time algorithm for generic~rigidity~in~3~dimensions}
\author{Josse \van{} Dobben de Bruyn \and Mykhaylo Tyomkyn}
\address{Department of Applied Mathematics, Faculty of Mathematics and Physics, Charles University}
\email[Josse van Dobben de Bruyn]{dobben@kam.mff.cuni.cz}
\email[Mykhaylo Tyomkyn]{tyomkyn@kam.mff.cuni.cz}
\thanks{Supported by GA\v{C}R grant 25-17377S}
\begin{document}
\begin{abstract}
We give a deterministic polynomial-time algorithm for deciding generic rigidity in three dimensions, resolving a problem that goes back to Maxwell in 1864.
\end{abstract}
\maketitle

\section{Introduction}

In 1864 James Clerk Maxwell~\cite{Maxwell} wrote that ``A frame of $s$ points in space requires in general $3s-6$ connecting lines to render it
stiff.'' Two pages later, in describing his method for calculating the displacements of the joints of a frame under an external load, he gave the following instruction. ``Select as many pieces of the frame as are sufficient to render all its points stiff.'' But which $3s-6$ bars should we select, and how do we decide whether such a selection is possible at all? A modern formulation of the problem is to determine whether a
given graph is generically rigid in three dimensions and, if so,
to find a minimally rigid spanning subgraph.

One may debate what would constitute a satisfactory answer to
this question. Asimow and Roth~\cite{AR, AR2}, building on earlier
work of Gluck~\cite{Gluck}, proved that a generic framework is
rigid if and only if it is infinitesimally rigid. This already
gives a finite algorithm, as one can compute the rank of the
rigidity matrix by expanding all its minors symbolically. Algorithmically, computing this rank is a special case of Edmonds' symbolic rank
problem~\cite{Edmonds}, for which the Schwartz--Zippel lemma~\cite{Schwartz, Zippel} gives a randomised
polynomial-time algorithm. Thus the decision problem belongs to
the complexity class $\mathrm{RP}\subseteq\mathrm{NP}$.
It is widely believed, though still open, that
$\mathrm{RP}=\mathrm{P}$. Very recently, Jackson and Tanigawa~\cite{JT} showed that the decision problem also lies in $\mathrm{coNP}$. 

Arguably, a satisfactory modern answer to Maxwell's question would be a deterministic polynomial-time algorithm for deciding
generic rigidity in three dimensions (see e.g.~\cite{BCDZ, BG, JT, JV}). The purpose of this note
is to give such an algorithm. The proof is short and combines three fundamental theorems, each being recent or very recent. The main idea is to consider non-commutative representations.

We first observe that rigidity representations can be considered over skew fields. A theorem of Klep, Vinnikov and Vol\v{c}i\v{c}~\cite{KVV} establishes a universal skew field of fractions (see definition below) for the tensor product of three free associative algebras in disjoint sets of variables. We show that the rigidity representation over this skew field gives a matroid $M$, which is a $K_5$-matroid, i.e. every copy of $K_5$ is a circuit, and which is freer than the generic rigidity matroid $\R_3$. By the very recent result of Jackson and Tanigawa~\cite{JT}, $\R_3$ is the unique freest $K_5$-matroid, and so we obtain $M=\R_3$ for all orders. We then invoke a theorem of Arvind, Chatterjee and Mukhopadhyay~\cite{ACM}, which applies in precisely this setting and gives the desired polynomial algorithm. 
\section{Rigidity over skew fields}

Let $V=\{1,\ldots,n\}$, where $n\geq 1$. For $S\subseteq V$, write
$K(S)$ for the edge set of the complete graph on $S$. For $i\in V$, put
$p_i=(x_i,y_i,z_i)$, where the $3n$ coordinates are algebraically
independent over $\Q$. Let $B$ be the following matrix with rows indexed by $K(V)$
and three columns for each vertex. The row of $ij$ has $p_i-p_j$ at $i$,
$p_j-p_i$ at $j$ and zeros elsewhere. Over the field of rational functions
in the coordinates, the rows of $B$ represent the generic
three-dimensional rigidity matroid $\R_3(V)$ (see~\cite{GSS}).

We now read the entries of $B$ in the algebra
$$
 A=\Q\langle x_1,\ldots,x_n\rangle
 \otimes_{\Q}\Q\langle y_1,\ldots,y_n\rangle
 \otimes_{\Q}\Q\langle z_1,\ldots,z_n\rangle.
$$
Each factor is a free associative algebra, while variables from distinct
factors commute. 

Let $D$ be a skew field and $R$ a subring of $D$. We say that
$R$ \emph{generates} $D$ as a skew field if we can obtain every
element of $D$ from elements of $R$ by finitely many additions,
subtractions, multiplications and inversions of nonzero elements.
In this case we call $D$ a \emph{skew field of fractions} of $R$. Klep, Vinnikov and Vol\v{c}i\v{c}~\cite{KVV}
proved the following.
\begin{theorem}\label{thm:field}
Let $k$ be a positive integer and $T_1,\ldots,T_k$ disjoint finite sets
of variables. Then the algebra
$$
 A_k=\Q\langle T_1\rangle\otimes_{\Q}\cdots\otimes_{\Q}\Q\langle T_k\rangle
$$
admits a universal skew field of fractions $D_k$. That is, there exists a skew field of fractions $D_k$ of $A_k$
such that for every skew field $E$, every ring homomorphism
$\varphi:A_k\to E$ and every matrix $L$ over $A_k$, we have
$$
\operatorname{rank}_{D_k} L
\geq \operatorname{rank}_E \varphi(L),
$$
where $\varphi(L)$ denotes the entrywise application of $\varphi$
to $L$.
\end{theorem}
In our case we use $k=3$ and put 
$$
 T_1=\{x_i:i\in V\}, \ \ T_2=\{y_i:i\in V\}, 
 \ \ \text{and}  \ \ T_3=\{z_i:i\in V\}, 
$$
so that $A_3=A$. Theorem~\ref{thm:field} gives a universal skew field $D=D_3$. 

For a matroid $N$, we write $r_N$ for its rank function. A matroid on
$K(V)$ is a \emph{$K_5$-matroid} if each copy of $K_5$ is a circuit. Let $M$ be the row matroid of $B$ over $D$, with coefficients acting
on the left. Let $K$ be the field of rational functions over $\Q$ in
the commuting variables $T_1 \sqcup T_2 \sqcup T_3$, and let
$\varphi:A_3\to K$ be the ring homomorphism mapping each variable
to its commuting copy. Then $\varphi(B)$ is the generic rigidity
matrix in three dimensions. 

\begin{lemma}\label{lem:K5}
$M$ is a $K_5$-matroid.
\end{lemma}

\begin{proof}
	Fix a $5$-vertex set $S\subseteq V$. For convenience, relabel the vertices of $S$ as $1,2,3,4,5$. Let $B_S$ be the $10\times15$
	submatrix of $B$ on the rows of $K(S)$ and the columns of $S$.
    \begingroup
\scriptsize
\setlength{\arraycolsep}{1.5pt}
\medmuskip=0mu
\renewcommand{\arraystretch}{1.3}
$$
B_S=
\left(
\begin{array}{ccc|ccc|ccc|ccc|ccc}
x_1-x_2&y_1-y_2&z_1-z_2&x_2-x_1&y_2-y_1&z_2-z_1&0&0&0&0&0&0&0&0&0\\
x_1-x_3&y_1-y_3&z_1-z_3&0&0&0&x_3-x_1&y_3-y_1&z_3-z_1&0&0&0&0&0&0\\
x_1-x_4&y_1-y_4&z_1-z_4&0&0&0&0&0&0&x_4-x_1&y_4-y_1&z_4-z_1&0&0&0\\
x_1-x_5&y_1-y_5&z_1-z_5&0&0&0&0&0&0&0&0&0&x_5-x_1&y_5-y_1&z_5-z_1\\
0&0&0&x_2-x_3&y_2-y_3&z_2-z_3&x_3-x_2&y_3-y_2&z_3-z_2&0&0&0&0&0&0\\
0&0&0&x_2-x_4&y_2-y_4&z_2-z_4&0&0&0&x_4-x_2&y_4-y_2&z_4-z_2&0&0&0\\
0&0&0&x_2-x_5&y_2-y_5&z_2-z_5&0&0&0&0&0&0&x_5-x_2&y_5-y_2&z_5-z_2\\
0&0&0&0&0&0&x_3-x_4&y_3-y_4&z_3-z_4&x_4-x_3&y_4-y_3&z_4-z_3&0&0&0\\
0&0&0&0&0&0&x_3-x_5&y_3-y_5&z_3-z_5&0&0&0&x_5-x_3&y_5-y_3&z_5-z_3\\
0&0&0&0&0&0&0&0&0&x_4-x_5&y_4-y_5&z_4-z_5&x_5-x_4&y_5-y_4&z_5-z_4
\end{array}
\right).
$$
\endgroup
	
Let $T$ be the following $15\times6$ matrix.
$$
\llap{$T={}$}\!\left(
\begin{array}{@{}CCC|@{\quad}CCC@{}}
	1&0&0&y_1&z_1&0\\
	0&1&0&\mminus x_1&0&z_1\\
	0&0&1&0&\mminus x_1&\mminus y_1\\ \hline
	1&0&0&y_2&z_2&0\\
	0&1&0&\mminus x_2&0&z_2\\
	0&0&1&0&\mminus x_2&\mminus y_2\\ \hline
	1&0&0&y_3&z_3&0\\
	0&1&0&\mminus x_3&0&z_3\\
	0&0&1&0&\mminus x_3&\mminus y_3\\ \hline
	1&0&0&y_4&z_4&0\\
	0&1&0&\mminus x_4&0&z_4\\
	0&0&1&0&\mminus x_4&\mminus y_4\\ \hline
	1&0&0&y_5&z_5&0\\
	0&1&0&\mminus x_5&0&z_5\\
	0&0&1&0&\mminus x_5&\mminus y_5
\end{array}
\right).
$$
We claim that the columns of $T$ lie in the right kernel of $B_S$. This is immediate for the first three columns. To see that this also holds for the last three columns, observe that the product of row $ij$ with the fourth column of $T$ is 
$$(x_i-x_j)(y_i-y_j)-(y_i-y_j)(x_i-x_j)=0
$$
since every $x$ commutes with every $y$. The same argument applies to the remaining two columns.

Let $\psi:A_3\to\Q$ be the ring homomorphism mapping $x_1$
and $y_2$ to $1$ and all other variables to $0$.
Taking rows $7,8,9,2,3,6$ of $\psi(T)$ in this order,
we obtain the lower triangular matrix
$$
\left(
\begin{array}{@{}CCC|@{\quad}CCC@{}}
	1&0&0&0&0&0\\
	0&1&0&0&0&0\\
	0&0&1&0&0&0\\ \hline
	0&1&0&\mminus 1&0&0\\
	0&0&1&0&\mminus 1&0\\
	0&0&1&0&0&\mminus 1
\end{array}
\right).
$$
Since this matrix has determinant $-1$, we have
$\rank_\Q\psi(T)=6$. By Theorem~\ref{thm:field}, we have
$$
\rank_D T\geq\rank_\Q\psi(T)=6.
$$
Thus the six columns of $T$ are linearly independent over $D$
with coefficients acting on the right.
	Since the left row rank and the right column rank agree over a skew
	field, we have $r_M(K(S))=\rank_D B_S\leq 15-6=9$.
	Since $K(S)$ is a circuit of $\R_3(V)$, any nine rows of
	$\varphi(B_S)$ are linearly independent over $K$.
	By Theorem~\ref{thm:field}, the corresponding rows of $B_S$
	are linearly independent over $D$.
	Hence $K(S)$ is a circuit of $M$, as required.
\end{proof}

For matroids $M_1,M_2$ on $K(V)$, we write $M_1\preceq M_2$ and say that $M_2$ is \emph{freer} than $M_1$ if every independent set of $M_1$ is independent in $M_2$. For $F\subseteq\binom{V}{2}$, let $B_F$
be the submatrix of $B$ consisting of the rows indexed by $F$.
By Theorem~\ref{thm:field}, we have
$$
r_M(F)=\operatorname{rank}_D B_F
\geq\operatorname{rank}_K\varphi(B_F)=r_{\R_3(V)}(F).
$$
Thus $\R_3(V)\preceq M$. On the other hand, Jackson and Tanigawa~\cite{JT} proved that $\R_3(V)$ is the unique freest
$K_5$-matroid on $K(V)$. By this theorem and Lemma~\ref{lem:K5},
we have $M\preceq\R_3(V)$. Together this gives
\begin{equation}\label{eq:equality}
 M=\R_3(V).
\end{equation}
\section{The algorithm}

We use the following special case of a theorem of Arvind,
Chatterjee and Mukhopadhyay~\cite{ACM} for the skew field
$D_k$ of Theorem~\ref{thm:field}.

\begin{theorem}\label{thm:ACM}
	Let $k\geq 1$ and $s\geq 2$ be integers, let
	$T_1,\ldots,T_k$ be disjoint sets of variables such that $|T_i|\leq s$
	for $1\leq i\leq k$, and let $L$ be an $s\times s$ matrix whose entries are linear
	forms in these variables with coefficients in $\{-1,0,1\}$.
	Then we can compute $\rank_{D_k}L$ deterministically using
	$s^{2^{O(k\log k)}}$ bit operations.
\end{theorem}
We apply this result to the rigidity matrix.
\begin{theorem}
Let $G=(V,F)$ be a finite simple graph. Then we can compute
$r_{\R_3(V)}(F)$ in deterministic polynomial time.
\end{theorem}

\begin{proof}
If $F=\emptyset$, return $0$. Otherwise, take the rows of $B$ indexed by $F$
and add zero rows or columns to form a square of order $s=\max\{|F|,3n\}$.
By~\eqref{eq:equality}, its rank over $D$ is $r_{\R_3(V)}(F)$.

Here we have three classes of $n\leq s$ variables each and coefficients
in $\{-1,0,1\}$. Thus Theorem~\ref{thm:ACM} applies with $k=3$ and
$D_3=D$. Since $s=O(n^2)$ and $k=3$, we have
$s^{2^{O(k\log k)}}=n^{O(1)}$.
\end{proof}

The theorem of Jackson and Tanigawa~\cite{JT}, combined with an earlier result of Clinch, Jackson and Tanigawa~\cite{CJT}, implies that the generic $3$-dimensional cofactor matroid $\mathcal C_3$ (also denoted $\mathcal C^1_2$)
coincides with $\R_3$. Hence, the algorithm computes its rank as well.

We now return to Maxwell's question. A graph $G=(V,F)$ is
generically rigid in three dimensions if and only if
$$
r_{\R_3(V)}(F)=r_{\R_3(V)}(K(V)).
$$
If equality holds, we consider the edges of $F$ in turn,
deleting an edge whenever its removal preserves the rank.
The remaining edges form a basis of $\R_3(V)$ and hence a
minimally rigid spanning subgraph of $G$. This requires at most
$|F|$ additional rank computations, so the entire procedure
takes deterministic polynomial time.

\section*{AI statement}

The construction and its connection to~\cite{ACM} and~\cite{KVV} were found by ChatGPT (Astra 6.0), prompted on 30 October 2026, before the appearance of~\cite{JT} on arXiv on 22 December 2026. The latter turned the algorithmic result of the present note from conditional on Graver's conjecture to unconditional.
The authors revised and rewrote the proof and take full responsibility for the mathematical content and the wording of this note.

\end{document}